\documentclass[11pt]{article}
\usepackage[margin=1in]{geometry}
\usepackage[T1]{fontenc}
\usepackage{lmodern}
\usepackage{amsmath,amssymb,amsthm}
\usepackage{tikz}
\usetikzlibrary{arrows.meta}
\usepackage[affil-it]{authblk}
\usepackage{indentfirst}
\usepackage[section]{placeins}
\usepackage{microtype}
\usepackage{hyperref}
\hypersetup{
  colorlinks=true,
  linkcolor=blue,
  filecolor=blue,
  urlcolor=blue,
  citecolor=cyan!65!black,
  pdftitle={All Ramsey numbers for trees versus odd cycles},
  pdfauthor={Ting Huang, Yanbo Zhang, and Yaojun Chen}
}

\newtheorem{theorem}{Theorem}
\newtheorem{conjecture}{Conjecture}
\newtheorem{lemma}{Lemma}
\newtheorem{corollary}{Corollary}
\newtheorem{claim}{Claim}
\newcommand{\ceil}[1]{\left\lceil #1\right\rceil}
\newcommand{\floor}[1]{\left\lfloor #1\right\rfloor}
\newcommand{\arxiv}[1]{\href{https://arxiv.org/abs/#1}{arXiv:#1}}
\begin{document}

\title{ All Ramsey numbers for trees versus odd cycles}
\author{Ting HUANG$^1$, Yanbo ZHANG$^2$, and Yaojun CHEN$^{1,}$\thanks{Corresponding author. Email: \href{mailto:yaojunc@nju.edu.cn}{yaojunc@nju.edu.cn}}\\
{\small $^1$School of Mathematics, Nanjing University, Nanjing 210093, China}\\
{\small $^2$School of Mathematical Sciences, Hebei Normal University, Shijiazhuang 050024, China}}
\date{}
\maketitle
\vspace{-1.8em}

\begin{quote}
\textbf{Abstract.} For two given graphs $G$ and $H$, the Ramsey number $R(G,H)$ is the least $N$ such that every red-blue edge coloring of the complete graph on $N$ vertices contains a red copy of $G$ or a blue copy of $H$.
Let $T$ be a tree on $n\ge 2$ vertices, and $\sigma(T)$ be the size of its smaller bipartition class. Let $C_m$ denote a cycle of length $m$.
We prove that
\[
 R(T,C_m)=\max\{2n-1,\,m+\sigma(T)-1\}
\]
for odd $m\ge 3$.
As a consequence, for odd $m\ge 5$,  $R(T,C_m)=2n-1$ holds for all trees $T$ if and only if $n\ge\ceil{(2m-1)/3}$,
which answers a question of Burr, Erd\H{o}s, Faudree, Rousseau, and Schelp (Trans. AMS, 1982).


\end{quote}

\section{Introduction}

All graphs are finite and simple. Let $K_n$ denote a complete graph on $n$ vertices.
The \emph{Ramsey number} $R(G,H)$ is the least $N$ such that every red-blue edge coloring of $K_N$ contains a red copy of $G$ or a blue copy of $H$.
Copies need not be induced.
We write $P_n$ for the path on $n$ vertices and $C_m$ for the cycle of length $m$.

Let $T$ be a tree of order $n\ge 2$.
Since $T$ is connected and bipartite, its bipartition is unique up to interchanging the two classes.
We denote the size of the smaller class by $\sigma(T)$, allowing the two classes to have equal size.
Our main result gives $R(T,C_m)$ in terms of $n$, $m$, and $\sigma(T)$ alone.

\begin{theorem}\label{mr}
For every tree $T$ of order $n\ge 2$ and every odd integer $m\ge 3$,
\[
 R(T,C_m)=\max\{2n-1,\,m+\sigma(T)-1\}.
\]
\end{theorem}

For a fixed tree $T$ and odd $m$, Theorem~\ref{mr} gives $R(T,C_m)=2n-1$ precisely when $m\le 2n-\sigma(T)$.
When $m>2n-\sigma(T)$, $R(T,C_m)=m+\sigma(T)-1$.
Among trees of order $n$, the star $K_{1,n-1}$ has the smallest possible value of $\sigma(T)$, namely $1$, and the path $P_n$ has the largest, namely $\floor{n/2}$.
Substituting these values in Theorem~\ref{mr} gives the previous results.
\begin{theorem}[Lawrence~\cite{Lawrence1973}]\label{L} Let $K_{1,n-1}$ be a star of order $n$ and $m\ge 3$ be odd. Then $R(K_{1,n-1},C_m)=\max\{2n-1,m\}$.
\end{theorem}

\begin{theorem}[Faudree, Lawrence, Parsons, and Schelp~\cite{Faudree1974}]\label{FLPS} Let $m\ge 3$ be odd. Then $R(P_n,C_m)=\max\{2n-1,m+\floor{n/2}-1\}$.
\end{theorem}

When does $R(T,C_m)=2n-1$ hold for \emph{every} tree of order $n$?
For $m=3$, Chv\'atal's theorem on trees versus complete graphs~\cite{Chvatal1977} gives this equality for all $n\ge 2$.
For each odd $m\ge 5$, let $f(m)$ be the least integer such that $R(T,C_m)=2n-1$ for all $n\ge f(m)$ and all trees $T$ of order $n$.
In 1982, Burr, Erd\H{o}s, Faudree, Rousseau, and Schelp~\cite{BEFRS1982} proved that $f(m)\le 756m^{10}$ and asked for the exact value of $f(m)$.
Brennan~\cite{Brennan2016} obtained the first linear bound, $f(m)\le 25m$.
Fan and Lin~\cite{FanLin2025} improved this bound to $4m-8$.
In a recent paper~\cite{HZC}, we proved that $f(m)\le 2m-4$ and posed the following.

\begin{conjecture}[Huang, Zhang, and Chen \cite{HZC}]\label{HZC} $f(m)=\ceil{(2m-1)/3}$ for odd $m\ge 5$.
\end{conjecture}

Lin and You~\cite{LY} proved the conjecture for all sufficiently large odd $m$.
Their proof uses the dense case of the Loebl--Koml\'os--S\'os theorem and a cycle extension argument.
Zhi, Zeng, and Zhang~\cite{ZZZ} determined the first two thresholds, $f(5)=3$ and $f(7)=5$.
Correia~\cite{Correia} reported a computer-assisted verification for the odd values of $m$ from $5$ to $21$.
Theorem~\ref{mr} yields the conjectured threshold for every odd $m\ge 5$.

\begin{corollary}\label{threshold}
For every odd integer $m\ge 5$, we have $f(m)=\ceil{(2m-1)/3}$.
\end{corollary}

\begin{proof}
Every tree $T$ of order $n$ satisfies $\sigma(T)\le\floor{n/2}$, with equality for $P_n$.
It follows from Theorem~\ref{mr} that the maximum of $R(T,C_m)$ over all such trees is $\max\{2n-1,m+\floor{n/2}-1\}$.
This maximum is $2n-1$ if and only if
$m\le 2n-\floor{n/2}=\ceil{3n/2}=\floor{(3n+1)/2}$.
Since $m$ and $n$ are integers, this is equivalent to $2m\le 3n+1$, or $n\ge\ceil{(2m-1)/3}$.
At $n=\ceil{(2m-1)/3}-1\ge 2$, the path $P_n$ therefore satisfies $R(P_n,C_m)>2n-1$.
\end{proof}

The second term in Theorem~\ref{mr} also occurs in the study of Ramsey goodness of long cycles.
For example, the result of Haslegrave, Hyde, Kim, and Liu~\cite{HHKL} for cycles versus general graphs gives $R(C_m,T)=m+\sigma(T)-1$ whenever $m$ is at least a sufficiently large constant multiple of $n$.
Interchanging the colors gives $R(C_m,T)=R(T,C_m)$.
For odd $m$, Theorem~\ref{mr} identifies the exact condition for this formula, namely $m\ge 2n-\sigma(T)$.

Let $c(G)$ denote the length of a longest cycle in a graph $G$. In a red-blue edge coloring of $K_N$, we always write $R$ and $B$ for the spanning subgraphs formed by the red and blue edges, respectively.

To explain the idea for proving Theorem \ref{mr}, consider a red-blue edge coloring of $K_N$ with $N=\max\{2n-1,\,m+\sigma(T)-1\}\ge 2n-1$ and $R$ contains no  $T$.
Zhang, Broersma, and Chen~\cite{ZBC} used an edge count technique to find blue cycles when $N=2n-1$ and $T$ satisfies the Erd\H{o}s--S\'os conjecture.
The Erd\H{o}s--S\'os theorem (Lemma~\ref{es}) now allows us to use this argument for every tree.
It gives cycles of every length from $3$ to $c(B)\ge n+1$ in $B$.
We try to extend this range to $N-\sigma(T)+1$ to find a blue $C_m$ by examining a longest cycle in $B$. If this does not work, then at least $\sigma(T)$ vertices lie outside this longest cycle. We try to embed the smaller class of $T$ outside the cycle and the nonleaves of the other class on the cycle, and finally we can embed $T$ into $R$.

\section{Preliminaries}\label{prelim}

For a graph $G$, let $V(G)$ be its vertex set and $e(G)$ its number of edges.
For $v\in V(G)$, let $N_G(v)$ denote its neighborhood and let $d_G(v)=|N_G(v)|$.
For $S\subseteq V(G)$, let $G[S]$ denote the subgraph induced by $S$.

The first three lemmas allow us to pass from a bound on the number of red edges to a range of blue cycle lengths.

\begin{lemma}[Erd\H{o}s--S\'os theorem~\cite{RS,Wood}]\label{es}
Let $t\ge 2$ be an integer.
Every graph of average degree greater than $t-2$ contains every tree of order $t$.
\end{lemma}

\begin{lemma}[Erd\H{o}s and Gallai~\cite{EG}]\label{eg}
Let $k\ge 2$ be an integer.
Every graph of order $N$ with more than $(N-1)k/2$ edges contains a cycle of length greater than $k$.
\end{lemma}

\begin{lemma}[Brandt~\cite{Brandt}]\label{brandt}
If a nonbipartite graph $G$ of order $N$ has more than $(N-1)^2/4+1$ edges, then it contains a cycle of every length from $3$ to $c(G)$.
\end{lemma}

We also use Hall's marriage theorem.

\begin{lemma}[Hall~\cite{Hall}]\label{hall}
Let $I$ be a finite set, and let $L(u)$ be a finite set for each $u\in I$.
It is possible to choose distinct representatives $x_u\in L(u)$ for all $u\in I$ if and only if
\[
 \left|\bigcup_{u\in J}L(u)\right|\ge |J|\qquad\text{for every }J\subseteq I.
\]
\end{lemma}

We next note some properties of longest cycles that will be used to embed $T$ in red when at least $\sigma(T)$ vertices lie outside a longest blue cycle.

Let $C$ be a longest cycle in a non-Hamiltonian graph $G$, and let $c$ be its length.
Fix a direction on $C$. For $x\in V(C)$, let $x^+$ and $x^-$ denote its successor and predecessor, respectively. For $S\subseteq V(C)$, write $S^+=\{x^+:x\in S\}$. Put $W=V(G)\setminus V(C)$ and write $G-C=G[W]$.
For $v\in V(G)$ and $S\subseteq V(G)$, let $N_S(v)=N_G(v)\cap S$ and $d_S(v)=|N_S(v)|$. We abbreviate $V(C)$ to $C$ in subscripts, and identify each component of $G-C$ with its vertex set. For each such component $H$, write
\[
 N_C(H)=\bigcup_{u\in H} N_C(u), \qquad A=N_C(H)^+.
\]
 
\begin{lemma}[Chen and Tian~\cite{ChenTian2003}]\label{exchange}
For any component $H$ of $G-C$, the following statements hold.
\begin{enumerate}
\setlength{\itemsep}{1pt}
\setlength{\parsep}{1pt}
\setlength{\parskip}{1pt}
\renewcommand{\labelenumi}{\textup{(\roman{enumi})}}
\item $N_C(H)\cap A=\varnothing$ and $A$ is independent in $G$;
\item For every other component $H'$ of $G-C$, we have $|A\cap N_C(H')|\le 1$;
\item For any two distinct vertices $z,z'\in A$, we have $d_C(z)+d_C(z')\le c$.
\end{enumerate}
\end{lemma}

\section{Proof of Theorem~\ref{mr}}\label{proof}

Let $X$ and $Y$ be the bipartition classes of $T$, where
\[
 a=|X|=\sigma(T),\qquad b=|Y|=n-a,\qquad a\le b.
\]
Set $N=\max\{2n-1,m+\sigma(T)-1\}=\max\{2n-1,m+a-1\}$.
\vskip 2mm
If $N=2n-1$, then color $K_{2n-2}$ so that the red graph is $K_{n-1}\cup K_{n-1} $. Since $T$ is connected and the blue graph is bipartite, we have $R(T,C_m)\ge 2n-1=N$.

If $N=m+a-1$, then $m\ge 2n-a\ge \lceil \frac{3n}{2}\rceil>a$. Color $K_{m+a-2}$ so that the blue graph is $K_{m-1}\cup K_{a-1}$, then the blue graph has no $C_m$. Because the red graph is the complete bipartite graph $K_{m-1,a-1}$ for which neither bipartition class of $T$ fits into the smaller part, there is no red copy of $T$. Hence, $R(T,C_m)\ge m+a-1=N$.

Therefore, we have $R(T,C_m)\ge N$. Thus, it is sufficient to show that
$R(T,C_m)\le N$.
\vskip 2mm
Suppose that there is a red-blue coloring of $K_N$ such that neither $R$ has a copy of $T$ nor $B$ contains a $C_m$. By Lemma \ref{es}, we have $2e(R)/N\leq n-2$ which implies 
\begin{equation}\label{density}
 2e(B)=N(N-1)-2e(R)\ge N(N-1)-N(n-2)= N(N-n+1).
\end{equation}
Since $N\ge 2n-1$, we have $N-n+1>N/2$ and hence $e(B)>N^2/4$.
A bipartite graph with parts of sizes $j$ and $N-j$ has at most $j(N-j)\le N^2/4$ edges, so $B$ is nonbipartite.
As $N\ge 3$, we also have $N^2/4>(N-1)^2/4+1$.
Let $C$ be a longest blue cycle and set $c=\lvert C\rvert$. By Lemma \ref{brandt},  $B$ contains cycles of every length from $3$ to $c$. Since $N\ge 2n-1$, we have $N-n+1\ge n$, and hence
\eqref{density} gives $2e(B)\ge Nn>(N-1)n$.
Applying Lemma~\ref{eg} with $k=n$, we have 
$c\ge n+1.$

Since $B$ contains cycles of every length from $3$ to $c$
but no $C_m$, we have $c\le m-1\le N-a$.
Put $W=V(K_N)\setminus V(C)$. Then
\begin{equation}\label{sizes}
 c\ge n+1=a+b+1>2a,\qquad |W|=N-c\ge a.
\end{equation}


Since $c\le N-a<N$, the blue graph $B$ is non-Hamiltonian. We apply Lemma~\ref{exchange} with $G=B$ and retain its notation for the rest of the proof.

\begin{claim}\label{outside} $d_R(u)\ge n$ for any $u\in W$.
\end{claim}
\begin{proof}
Fix a component $H$ of $B-C$ and put $A=N_C(H)^+$.
Note that, for any $u\in H$, all its blue neighbors lie in $(H\setminus\{u\})\cup N_C(H)$. Consequently $d_R(u)\ge N-|H|-|N_C(H)|$.
Suppose that $|H|+|N_C(H)|\ge n$.
If $|N_C(H)|\ge a$, place $X$ in the red clique $A$.
By Lemma~\ref{exchange}\textup{(i)}, every edge between $A$ and $H$ is red.
Thus the unused vertices of $A$ together with $H$ give at least $n-a=b$ common red neighbors of the images of $X$, enough to place $Y$.
If $|N_C(H)|<a$, then $|H|\ge n-|N_C(H)|>b\ge a$.
All edges between $H$ and $V(C)\setminus N_C(H)$ are red, and $c-|N_C(H)|\ge n+1-(a-1)=b+2$.
We can therefore place $X$ in $H$ and $Y$ in $V(C)\setminus N_C(H)$.
Both cases give a red $T$, a contradiction. Thus, we have $|H|+|N_C(H)|\le n-1$ which implies
that $d_R(u)\ge N-(n-1)\ge n$.
\end{proof}

In the following proof, we show that $R$ always contains a copy of $T$ that leads a contradiction. 
We say that \emph{place} a vertex of $T$ at a vertex of $K_N$ when
we choose the latter as its image in a red embedding. 

Our initial strategy is to place $X$ outside $C$ and the
nonleaves of $Y$ on $C$. The advantage of this strategy is
that every vertex outside $C$ has at least $n$ red neighbors
by Claim~\ref{outside}, allowing us to add the leaves of $Y$
greedily.
However, this strategy requires that each nonleaf $y\in Y$
be placed at a vertex of $C$ with at least $d_T(y)$ red
neighbors outside $C$. This may fail when some $y$ has
large degree. In this case,  the red edges between distinct components of $B-C$ are used to help us obtain a red embedding of $T$.

\vskip2mm
List the nonleaves of $Y$ as $y_1,\ldots,y_\ell$ in nonincreasing order of their degrees, and set $t_i=d_T(y_i)$. Since every edge of $T$ has exactly one endpoint in $Y$, we may count the $n-1$ edges of $T$ by their endpoints in $Y$. Each of the $b-\ell$ leaves in $Y$ contributes one edge, whereas each nonleaf $y_i$ contributes $t_i$ edges. Hence
$n-1=(b-\ell)+\sum_{i=1}^{\ell}t_i$,
and therefore
\begin{equation}\label{degrees}
\sum_{i=1}^{\ell}(t_i-1)
=\sum_{i=1}^{\ell}t_i-\ell
=n-1-b
=a-1.
\end{equation}
Since each nonleaf $y_i$ has degree $t_i\ge 2$, we have $t_i-1\ge 1$, and hence
$\sum_{i=1}^{\ell}(t_i-1)\ge \ell$.
Combining this with \eqref{degrees} gives $\ell\le a-1$. Moreover,
if $\ell=0$, every vertex of $Y$ is a leaf. Since $|W|\ge a$, we may place the vertices of $X$ at any $a$
distinct vertices of $W$. By Claim~\ref{outside}, each of these
vertices has at least $n$ red neighbors, so we can add the leaves
one at a time to obtain a red copy of $T$.
We may therefore assume that $\ell\ge 1$. Since
$t_1\ge t_2\ge\cdots\ge t_\ell$, for $1\le i\le\ell$, \eqref{degrees} gives
$i(t_i-1)\le \sum_{j=1}^{i}(t_j-1)
 \le \sum_{j=1}^{\ell}(t_j-1)=a-1
$.

Choose a component $H_0$ of $B-C$ maximizing $|N_C(H_0)|$, and set
$d=|N_C(H_0)|$ and $A=N_C(H_0)^+$. For each $u\in W$, by the choice of $H_0$, the vertex
$u$ has at most $d$ blue neighbors on $C$.
If $d\le 1$, then note that $c\ge n+1$, any $a$ vertices of $W$ have at least
$c-a\ge b+1$ common red neighbors on $C$.
Thus $R$ contains a copy of $K_{a,b}$ and hence a copy
of $T$, a contradiction. We may therefore assume that $d\ge 2$.

Choose a vertex $w\in H_0$. Since $|W|\ge a$, we can take $w$ together
with any $a-1$ other vertices of $W$ to form a set $U$. By
Lemma~\ref{exchange}\textup{(i)}, $A\subseteq N_R(w)$.
We first try to place the vertices of $X$ at distinct vertices of $U$. If we place $y_i$ at a vertex $v\in A$,
its $t_i$ neighbors must occupy distinct red neighbors of $v$ in $U$.
Let $A=\{v_1,\ldots,v_d\}$ so that
\[
 U_i=N_B(v_i)\cap U,\qquad |U_1|\le\cdots\le |U_d|.
\]
By Lemma~\ref{exchange}\textup{(i)}, each $U_i$ is disjoint
from $H_0$. By Lemma~\ref{exchange}\textup{(ii)}, every other
component of $B-C$ intersects at most one $U_i$. Hence the
sets $U_i$ are pairwise disjoint and none of them contains $w$, so
\begin{equation}\label{disjoint}
 \sum_{i=1}^d |U_i|\le a-1.
\end{equation}
We first consider placing
$y_i$ at $v_i$. This requires
$t_i\le a-|U_i|$ for each such $i$.
This holds whenever
$2\le i\le\ell$ and $i<d$. In fact, since $i\ge 2$, by \eqref{degrees} we have $2(t_i-1)\le (t_1-1)+(t_i-1)\le a-1$. Because $i<d$, by \eqref{disjoint} we have  $2|U_i|\le |U_i|+|U_d|\le a-1$. Let $q=\min\{\ell,d-1\}\ge 1$.
 If $q\ge 2$, the two preceding
inequalities give
$$t_i\le a-|U_i|~~\text{for}~~
2\le i\le q.$$
If $q=1$, we need only
consider $i=1$.
For $i=1$, however, the estimate may fail. That is, $v_1$ may have
fewer than $t_1$ red neighbors in $U$.
We distinguish the two cases
$t_1\le a-|U_1|$ and $t_1> a-|U_1|$.

\vskip 2mm
\noindent{\bf Case 1. \texorpdfstring{$t_1\le a-|U_1|$}{v1 has at least t1 red neighbors in U}}
\vskip 2mm
By the assumption for $i=1$ and the
preceding estimate for $i\ge2$, we have
\begin{equation}\label{fit}
 t_i\le a-|U_i| \qquad (1\le i\le q).
\end{equation}
As the first step for embedding $T$ into $R$, we place $y_i$ at $v_i$ for $1\le i\le q$.


\vskip 2mm
Secondly, we try to choose a position in $U$ for each vertex of $X$ so that, for
each $i\le q$, all neighbors of $y_i$ are placed at red neighbors
of $v_i$.
If $u\in U_i$ for some $i\le q$, then $uv_i$ is blue, so no neighbor
of $y_i$ can be placed at $u$. Since the sets $U_i$ are disjoint,
$u$ is joined in red to all the other chosen $v_j$.
Thus the candidates for position $u$ are precisely the vertices of
$X\setminus N_T(y_i)$.

Set $I=U_1\cup\cdots\cup U_q$.
For each $u\in U_i$, let
$L(u)=X\setminus N_T(y_i)$ be the set of vertices that can be
placed at $u$. Let $J\subseteq I$ and
$J\ne\varnothing$.
If $J\subseteq U_i$ for some $i$, then by~\eqref{fit},
$\left|\bigcup_{u\in J}L(u)\right|
    =a-t_i\ge |U_i|\ge |J|$.
Otherwise, $J$ intersects two distinct sets $U_i$ and $U_j$.
By the definition of $L(u)$, we have
$X\setminus\bigcup_{u\in J}L(u)
    \subseteq N_T(y_i)\cap N_T(y_j)$.
Since $T$ is a tree, $|N_T(y_i)\cap N_T(y_j)|\le 1$. Hence, by~\eqref{disjoint},
$\left|\bigcup_{u\in J}L(u)\right|
    \ge a-1\ge |I|\ge |J|$. Thus,
\[
    \left|\bigcup_{u\in J}L(u)\right|\ge |J|
    \qquad\text{for every } J\subseteq I.
\]
By Lemma~\ref{hall}, we can choose pairwise distinct vertices
$x_u\in L(u)$ for all $u\in I$. Place each $x_u$ at $u$.
If $x_uy_i\in E(T)$ for some $i\le q$, then $u\notin U_i$
by the definition of $L(u)$, and hence $uv_i$ is red.
Since every vertex of $U\setminus I$ is joined in red to all
of $v_1,\ldots,v_q$, the remaining vertices of $X$ can be
placed there in any order.

If any nonleaf remains, then $q<\ell$. Since $q=\min\{\ell,d-1\}$,
we have $q=d-1$, so the remaining nonleaves are $y_d,\ldots,y_\ell$.
We place them on $C$ in this order.

The $t_i$ neighbors of $y_i$ have already been placed at
distinct vertices of $U$. To place $y_i$, we need an unused vertex of $C$ joined in red
to all $t_i$ of their positions. Since only $i-1$ vertices of $C$ have been used to place
$y_1,\ldots,y_{i-1}$, it suffices to show that these $t_i$
vertices of $U$ have at least $i$ common red neighbors on $C$.

Suppose first that $t_i\ge 3$. Since each of the $t_i$ vertices
in $U$ has at most $d$ blue neighbors on $C$, they have at least
$c-dt_i$ common red neighbors on $C$. The vertices $y_1,\ldots,y_i$ all have degree at least $t_i$,
so~\eqref{degrees} gives $i(t_i-1)\le a-1$. Using $d\le i$ and $t_i+1\le 2(t_i-1)$,
we obtain
$dt_i+i\le i(t_i+1)\le 2i(t_i-1)\le 2(a-1)<c$.
Thus $c-dt_i>i$, and hence there are at least $i$ suitable
positions for $y_i$ on $C$.

Suppose now that $t_i=2$, and let $u,u'\in U$ be the positions of
the two neighbors of $y_i$. Let $H$ and $H'$ be the components of
$B-C$ containing $u$ and $u'$, respectively, and put $Z=N_C(H)\cup N_C(H')$.
Every vertex of $C$ outside $Z$ is joined in red to both $u$ and $u'$.
 It therefore suffices to show that $c-|Z|\ge i$.
By Lemma~\ref{exchange}\textup{(i)}, no two vertices of $N_C(H)$
are consecutive on $C$, and the same holds for $N_C(H')$.
Thus, if $H=H'$, every vertex of $Z$ has its successor outside
$Z$. If $H\ne H'$ and $v,v^+\in Z$, then $v\in N_C(H)$ and
$v^+\in N_C(H')$, or vice versa. By Lemma~\ref{exchange}\textup{(ii)}, among the
successors of vertices of $N_C(H)$, at most one has a blue
neighbor in $H'$, and hence at most one belongs to $N_C(H')$.
Interchanging $H$ and $H'$, we see that at most one vertex
of $N_C(H')$ has its successor in $N_C(H)$.
In either case, at least $|Z|-2$ vertices of $Z$ have their
successors outside $Z$. Since these successors are distinct,
we have $c-|Z|\ge |Z|-2$, which gives $|Z|\le (c+2)/2$.
Since $c>2a$ by~\eqref{sizes} and $\ell\le a-1$ by~\eqref{degrees},
it follows that
$c-|Z|\ge (c-2)/2\ge a-1\ge\ell\ge i$.

Thus we can always place $y_i$ at an unused common red
neighbor on $C$. By Claim~\ref{outside}, we can 
add the leaves of $Y$ greedily. This gives a red copy of $T$,
a contradiction.

\vskip 2mm
\noindent{\bf Case 2. \texorpdfstring{$t_1> a-|U_1|$}{v1 has fewer than t1 red neighbors in U}}
\vskip 2mm


By the choice of $v_1$, every vertex of $A$ has at most $a-|U_1|<t_1$
red neighbors in $U$. Thus we cannot place $y_1$ in $A$ with
all its neighbors in $U$.

Set $p=a-t_1$. 
Since $|U_1|\ge a-t_1+1=p+1$ and $|U_1|$ is the smallest of the sizes $|U_i|$, equations~\eqref{disjoint} and~\eqref{degrees} give
\begin{equation}\label{special}
 d(p+1)\le a-1,\qquad
 \ell-1\le \sum_{i=2}^{\ell}(t_i-1)=(a-1)-(t_1-1)=p.
\end{equation}
Thus $Y\setminus\{y_1\}$ contains at most $p$ nonleaves, and
$d_T(y)\le p+1$ for each $y\in Y\setminus\{y_1\}$.
Suppose all neighbors of $y\in Y\setminus\{y_1\}$ have been placed
in $W$. They occupy at most $p+1$ vertices, each with at most $d$
blue neighbors on $C$. Together these vertices therefore have at least
\begin{equation}\label{many}
 c-d(p+1)\ge c-a+1\ge b+2
\end{equation}
common red neighbors on $C$.

Suppose some $v\in V(C)$ has at most $p$ blue neighbors in $U$.
Then $v$ has at least $a-p=t_1$ red neighbors in $U$, so we can
place $y_1$ at $v$ and $X$ in $U$ such that all edges incident
with $y_1$ are red.
Since all neighbors of each $y\in Y\setminus\{y_1\}$ have been
placed in $U\subseteq W$, \eqref{many} gives at least
$(b+2)-1=b+1$ candidate positions for $y$ in $V(C)\setminus\{v\}$.
We can therefore place the remaining $b-1$ vertices greedily
to obtain a red copy of $T$, a contradiction.

We may therefore
assume that every vertex of $C$ has at least $p+1$ blue neighbors
in $U$ and hence fewer than $t_1$ red neighbors in $U$.
Thus we cannot place $y_1$ on $C$ with all its neighbors in
$U$.
Note that each vertex of $U$ has at most $d$ blue neighbors on $C$, so
counting blue edges between $U$ and $V(C)$ gives
$ad\ge c(p+1)>2a(p+1)$ by~\eqref{sizes}.
Thus $d>2(p+1)\ge 2$, and hence $d\ge 3$.
Choose $u_i\in U_i$ for $1\le i\le d$, which is possible
since $|U_i|\ge p+1$.
By Lemma~\ref{exchange}\textup{(i)} and~\textup{(ii)},
$w,u_1,\ldots,u_d$ lie in distinct components of $B-C$.
Thus $B-C$ has at least $d+1$ components.
Let $H$ be a smallest one, and set $h=|H|$.

We keep $U$ fixed but no longer require all of $X$ to be
placed in $U$.
Place $y_1$ at any vertex $u_0\in H$.
All edges from $u_0$ to $W\setminus H$ are red.
If $|W\setminus H|\ge a$, place $X$ in $W\setminus H$.
Inequality~\eqref{many} again allows us to place all of $Y\setminus\{y_1\}$ on $C$, giving a red $T$, a contradiction.

We may thus assume that $|W\setminus H|\le a-1$.
Since $B-C$ has at least $d$ other components, each of order
at least $h$, we have
\begin{equation}\label{small}
    dh\le |W\setminus H|\le a-1.
\end{equation}
Since $|W\setminus H|\ge a-h$, we can still place $a-h$ vertices of $X$
in $W\setminus H$. We shall choose a set $S$ of $h$ neighbors
of $y_1$ to place on $C$. Our embedding strategy is as follows.
\[
    y_1\mapsto u_0\in H,\qquad
    X\setminus S\longrightarrow W\setminus H,\qquad
    S\cup(Y\setminus\{y_1\})\longrightarrow V(C).
\]

To apply~\eqref{many} to each nonleaf in $Y\setminus\{y_1\}$,
we need to place all its neighbors in $W$. 
Let $X'$ be the
set of vertices of $X$ whose only nonleaf neighbor is $y_1$.
We shall choose $S$ from $X'$.
By~\eqref{special}, $\ell-1\le p$.
Since $T$ contains no $4$-cycle, each nonleaf in
$Y\setminus\{y_1\}$ has at most one common neighbor with $y_1$.
Hence
$|X'|\ge t_1-(\ell-1)\ge t_1-p=a-2p$.
By~\eqref{special}, \eqref{small}, and $d\ge 3$, both $p$
and $h$ are at most $(a-1)/3$. Hence $2p+h\le a-1$, which
gives $|X'|\ge a-2p\ge h+1$.
Choose any $h$ vertices of $X'$ to form $S$ and place the
vertices of $X\setminus S$ at distinct vertices of $W\setminus H$.

Since we shall place $h+b-1$ vertices of $T$ on $C$, we seek
$h$ red neighbors of $u_0$ on $C$, each having at least $b+h$
red neighbors on $C$. We first estimate the length of $C$.
Since $|W|\le a-1+h$ and $3h\le a-1$, we have
\begin{equation}\label{room}
    c=N-|W|\ge 2n-1-(a-1+h)=a+2b-h\ge 2b+2h+1.
\end{equation}

By the assumption that every vertex of $C$ has at least $p+1$ blue neighbors
in $U$, the sets
$N_C(u)$ with $u\in U$ cover $V(C)$, and so do their successor
sets $N_C(u)^+$.
 By Lemma~\ref{exchange}\textup{(iii)} applied to the component
of $B-C$ containing $u$, each $N_C(u)^+$ contains at most one
vertex with more than $c/2$ blue neighbors on $C$.
Hence at least $c-|U|=c-a$ vertices of $C$ have at most $c/2$ blue
neighbors and thus at least $\ceil{c/2}-1\ge b+h$ red neighbors
on $C$ by~\eqref{room}.
Since $u_0$ has at most $d$ blue neighbors on $C$, at least
$c-a-d$ of these vertices are red neighbors of $u_0$.
Using~\eqref{room}, $d\le a-1$ from~\eqref{special}, and
$b\ge a$, we obtain
$c-a-d\ge 2b+2h+1-a-(a-1)\ge 2h+2$.
Place the vertices of $S$ at any $h$ of these red neighbors
of $u_0$. Since $W\setminus H\subseteq N_R(u_0)$, all edges
incident with $y_1$ are now red.

It remains to place the $b-1$ vertices of $Y\setminus\{y_1\}$
on $C$. If $y\in Y\setminus\{y_1\}$ has a neighbor $x\in S$, then
$x$ is its only neighbor by our choice of $S$. Since we placed
$x$ at a vertex with at least $b+h$ red neighbors on $C$,
each of these red neighbors is a candidate for $y$.
Otherwise, all neighbors of $y$ have been placed in $W$.
By~\eqref{many}, \eqref{room}, and $b\ge a$, these vertices
have at least
$c-d(p+1)\ge c-a+1\ge b+2h+2$
common red neighbors on $C$.
In either case, there are at least $b+h$ candidate positions
for $y$ on $C$. At each step, at most $h+b-2$ vertices of $C$
are already in use, including the $h$ vertices chosen for $S$.
Thus we can place the remaining vertices of $Y$ greedily.
This gives a red copy of $T$, a contradiction.

Hence $R(T,C_m)\le N$. Together with the lower bound, this
proves Theorem~\ref{mr}.\hfill$\blacksquare$

\section*{Acknowledgments}
This research was supported by the National Key R\&D Program of China (Grant No.~2024YFA1013900), the National Natural Science Foundation of China (Grant Nos.~12471327 and 12671403), and the Natural Science Foundation of Hebei Province (Grant No.~A2026205045). Moreover, we know via private communication that  Hui Li and Yunshu Gao independently proved
$f(m)=\lceil(2m-1)/3\rceil$ by different method.
\section*{Declaration of AI use}

With the assistance of ChatGPT (GPT-6.3 Astra), the authors
found a red embedding of the tree when no suitable position
on $C$ was available for $y_1 \in Y$.
The authors have independently verified the argument and take
full responsibility for the content and correctness of this paper.

\end{document}